\documentclass[11pt,a4paper]{amsart}
\usepackage[utf8]{inputenc}
\usepackage[T1]{fontenc}
\usepackage{amsmath,amssymb,amsthm,mathrsfs,mathtools}
\usepackage[margin=2.7cm]{geometry}
\usepackage{enumitem}
\usepackage{xcolor}
\usepackage[colorlinks=true,linkcolor=blue!50!black,citecolor=blue!50!black,urlcolor=blue!50!black]{hyperref}

\newcommand{\g}{\mathfrak{g}}
\newcommand{\h}{\mathfrak{h}}
\newcommand{\n}{\mathfrak{n}}
\newcommand{\p}{\mathfrak{p}}
\renewcommand{\t}{\mathfrak{t}}
\newcommand{\osp}{\mathfrak{osp}}
\newcommand{\sltwo}{\mathfrak{sl}(2)}
\newcommand{\Vect}{\mathrm{Vect}}
\newcommand{\K}{\mathcal{K}}
\newcommand{\F}{\mathfrak{F}}
\newcommand{\D}{\mathfrak{D}}
\newcommand{\Fh}{\widehat{\mathfrak{F}}}
\newcommand{\Dh}{\widehat{\mathfrak{D}}}
\newcommand{\Dp}{\mathfrak{D}^{\mathrm{pol}}}
\newcommand{\Dc}{\mathfrak{D}^{\mathrm{cont}}}
\newcommand{\Oh}{\widehat{\mathcal{O}}}
\newcommand{\Lie}{\mathfrak{L}}
\newcommand{\eb}{\bar\eta}
\newcommand{\C}{\mathbb{C}}
\newcommand{\R}{\mathbb{R}}
\newcommand{\N}{\mathbb{N}}
\newcommand{\Hom}{\mathrm{Hom}}
\newcommand{\Ext}{\mathrm{Ext}}
\newcommand{\Tor}{\mathrm{Tor}}
\newcommand{\Coind}{\mathrm{Coind}}
\newcommand{\ev}{\varepsilon}
\newcommand{\Hr}{\mathrm{H}}
\newcommand{\Dlm}{\mathfrak D_{\lambda,\mu}}

\theoremstyle{plain}
\newtheorem{theorem}{Theorem}[section]
\newtheorem{lemma}[theorem]{Lemma}
\newtheorem{proposition}[theorem]{Proposition}

\theoremstyle{remark}
\newtheorem{remark}[theorem]{Remark}

\numberwithin{equation}{section}

\title[$\osp(2|2)$-Cohomology]{$\osp(2|2)$-Cohomology on differential operators}

\author{}
\address{}

\subjclass[2020]{17B56, 17B66, 17B70, 58A50}
\keywords{Lie superalgebra cohomology, orthosymplectic superalgebra, weighted densities, differential operators, Koszul duality}

\begin{document}

\author[Ben Ammar]{Mabrouk Ben Ammar}
\address{Universit\'e de Sfax, Facult\'e des Sciences, D\'epartement de Math\'ematiques, Laboratoire AGTS LR11ES53, BP 802, 3038 Sfax, Tunisie.}
\email{mabrouk.benammar@gmail.com}

\author[Mtawaa]{Wafa Mtawaa}
\address{Department of Mathematics, Faculty of Sciences of Tunis, University of Tunis El Manar, LR Analyse Non-Lin\'eaire et G\'eom\'etrie LR21ES08, El Manar 2, 2092 Tunis, Tunisia.}
\email{mtawaa.wafa@yahoo.fr}

\begin{abstract}
We compute the cohomology $\Hr^n(\osp(2|2),\D^{\,2}_{\lambda,\mu})$, $n\ge 0$, where $\D^{\,2}_{\lambda,\mu}$ is the space of linear \emph{differential operators} acting on weighted densities. For $n=1$, we recover the result of Ben Fraj and Boujelbene \cite{BFBo}, and for $n=2$, we obtain the new spaces that contain the obstructions to integrability of infinitesimal deformations of the $\osp(2|2)$-module of symbols. We prove that $\Hr^n(\osp(2|2),\D^{\,2}_{\lambda,\mu})=0$ for $n\geq4$ and we give explicit cocycles representing all classes for $n\le 3$.
\end{abstract}

\maketitle


\section{Introduction}

In representation theory, the cohomology of a Lie algebra $\g$ with
coefficients in a $\g$-module $V$ encodes fundamental information about
the interaction between the algebra and its representations. In
particular, the first cohomology group is related to derivations and
infinitesimal deformations, while the second cohomology group plays a
central role in extension problems and, in deformation theory, in
describing obstructions to the integrability of infinitesimal
deformations.

Let
\[
\mathcal F_\lambda=\{f(dx)^\lambda\mid f\in C^\infty(\R)\}
\]
denote the space of $\lambda$-densities on the real line, and let
$\mathcal D_{\lambda,\mu}$ denote the space of linear differential
operators from $\mathcal F_\lambda$ to $\mathcal F_\mu$ (we write
$\F^n_\lambda$ and $\D^n_{\lambda,\mu}$ for the corresponding spaces on
$\R^{1|n}$). These spaces carry natural $\Vect(\R)$-module structures
and, in particular, modules over its projective subalgebra $\sltwo$,
spanned by $\partial_x$, $x\partial_x$ and $x^2\partial_x$. The
cohomology groups $\Hr^n(\sltwo,\mathcal D_{\lambda,\mu})$
(see Lecomte~\cite{Lec} and the references therein) play a fundamental
role in the deformation theory of $\sltwo$-modules of symbols,
\[
\mathcal S_{\mu-\lambda}
=\bigoplus_{k\geq 0}\mathcal F_{\mu-\lambda-k}
\]
(see \cite{ABFO,AALO,NR}).

A natural supergeometric generalization of this framework is obtained
by replacing the real line with the superspace $\R^{1|n}$, equipped with
its standard contact structure defined by the contact form $\alpha_n$,
and replacing $\sltwo$ with the orthosymplectic Lie superalgebra
$\osp(n|2)\subset\K(n)$, where $\K(n)$ denotes the Lie superalgebra of
contact vector fields on $\R^{1|n}$.

The cohomology of these superalgebras with coefficients in spaces of
differential operators has been investigated in several works. For
$n=1$, Basdouri and Ben Ammar~\cite{BBA} computed
$\Hr^1(\osp(1|2),\D^1_{\lambda,\mu})$. For $n=2$, Ben Fraj~\cite{BF}
studied the cohomology of $\K(2)$, while Ben Fraj and
Boujelbene~\cite{BFBo} determined the first cohomology group of
$\osp(2|2)$ with coefficients in $\D^2_{\lambda,\mu}$. More precisely,
they established that
\begin{equation}\label{eq:H1BFB}
\Hr^1(\osp(2|2),\D^2_{\lambda,\mu})
\simeq
\begin{cases}
\R^2, & \text{if }\mu=\lambda,\\[2mm]
\R^3, & \text{if }(\lambda,\mu)=(-\frac k2,\frac k2),
\quad k\in\N\setminus\{0\},\\[2mm]
0, & \text{otherwise}.
\end{cases}
\end{equation}

Their approach relies on a relative cohomology argument and proceeds in
three main steps. First, they compute the cohomology of the subalgebra
$\osp(1|2)$ with coefficients in $\D^2_{\lambda,\mu}$. The super Lie algebra $\mathcal{K}(1)$ can be realised as subalgebra of $\mathcal{K}(2)$; so, in a second step, they reduced the computation
 to the case $n=1$ by means of the decomposition via the $\mathcal{K}(1)$-isomorphism:
\[ 
\begin{aligned}
\D^2_{\lambda,\mu}\simeq {}
\D^1_{\lambda,\mu}
\oplus
\D^1_{\lambda+\frac12,\mu+\frac12}
\oplus
\Pi\left(
\D^1_{\lambda,\mu+\frac12}
\oplus
\D^1_{\lambda+\frac12,\mu}
\right),
\end{aligned}
\]
where $\Pi$ denotes the parity-reversal functor. Next, they determine
the relative cohomology with respect to $\osp(1|2)$, which requires the
classification of $\osp(1|2)$-invariant bilinear differential operators.
Finally, these two computations are combined through a gluing argument.

Going beyond the second cohomological degree within this framework is
substantially more difficult. In particular, a similar computation of
the second cohomology space would require determining
$\mathrm{H}^2(\osp(1|2),\D^1_{\lambda,\mu})$, classifying invariant trilinear
differential operators on $\h\otimes\h\otimes\F^1_\lambda$ (where
$\h=\osp(2|2)/\osp(1|2)$), and analyzing the differentials arising in a
Hochschild--Serre spectral sequence. These additional steps lead to a
lengthy and technically demanding calculation.

In the present paper, we develop a different approach that makes it
possible to compute the cohomology groups in all degrees simultaneously.
Our method exploits the geometry of the superspace $\R^{1|2}$ and, more
specifically, the structure of the isotropy superalgebra at the origin.
The key idea is to filter $\D^2_{\lambda,\mu}$ according to the order of
differential operators and thereby relate its cohomology to that of
modules coinduced from finite-dimensional modules over the isotropy
superalgebra $\g_0$ of the origin. At the level of formal coefficients,
this reduction goes through the corresponding jet modules. The passage
to polynomial coefficients follows from the weight decomposition, while
the smooth case is recovered by showing that the contribution of the flat
part is acyclic.

The Eckmann--Shapiro lemma then reduces the computation to the
cohomology of $\g_0$ with coefficients in the jet module
$M=M_{\lambda,\mu}$. The isotropy superalgebra admits a semidirect
product decomposition
\[
\g_0=\t\ltimes\n,
\]
where $\t$ is a two-dimensional abelian torus, generated by the Euler
vector field and the rotation of the odd variables, and $\n$ is a
nilpotent superalgebra. The enveloping algebra $U(\n)$ is a quadratic
monomial algebra and is therefore Koszul. Moreover, the action of $\t$ is
semisimple, so the computation reduces to the weight-zero subcomplex.
These properties make it possible to perform the calculation degree by
degree and weight by weight.

Our main result is Theorem~\ref{thm:main}: $\mathrm{H}^n(\osp(2|2),\D^2_{\lambda,\mu})$
vanishes unless $\mu=\lambda$ or $(\lambda,\mu)=(-\frac k2,\frac k2)$ with
$k\ge1$; its Poincar\'e polynomial is $(1+t)^2$ in the first case and
$(1+t)^3$ in the second, and all classes are even. In particular, the
computation of the second cohomology group is new, and the cohomology is
concentrated in degrees at most three. This bound is of the form
\[
\dim\t+1=2+1=3,
\]
where $1$ is the largest $p$ for which $\Hr^p(\n,M)^{\t}\neq0$. We stress that
this is not the global dimension of $U(\n)$: the Koszul dual of $U(\n)$ is
infinite-dimensional, so $U(\n)$ has infinite global dimension, and the
vanishing of $\Hr^p(\n,M)^{\t}$ for $p\ge2$ comes from a charge argument
specific to the jet modules (Proposition~\ref{prop:n}). For $\sltwo$
and $\osp(1|2)$, the algebra $U(\n)$ is a polynomial algebra in one
variable, and the same method gives the bound $1+1=2$.

\medskip
In this paper, Section~\ref{sec:def} recalls the necessary definitions
and preliminary results. Section~\ref{sec:results} presents the main
results and their corollaries. Section~\ref{sec:proofs} is devoted to
their proofs, organized into a sequence of lemmas, and provides explicit
representatives of the cohomology classes.

\section{Definitions and notation}\label{sec:def}

Throughout, vector spaces are over $\C$; for real coefficients $\Hr^n(\g,V_\R)\otimes\C=\Hr^n(\g_\C,V_\C)$, so the dimensions are the same.

\subsection{Contact vector fields and $\osp(2|2)$}

Let $C^\infty(\R^{1|2})$ consist of the functions $$F=f_0(x)+f_1(x)\theta_1+f_2(x)\theta_2+f_{12}(x)\theta_1\theta_2,$$ where $x$ is even variable and $\theta_1,\theta_2$ are the odd (satisfying $\theta_i\theta_j=-\theta_j\theta_i$). Put $\partial_i=\partial/\partial\theta_i$ and 
$$
\eta_i=\partial_i+\theta_i\partial_x\quad\text{and}\quad\eb_i=\partial_i-\theta_i\partial_x,
$$
so that
$$
\partial_x=\eta_i^2\quad\text{and}\quad \partial_i=\eta_i-\theta_i \eta_i^2.
$$
The standard contact structure on the superspace $\mathbb{R}^{1|1}$ is given by the $1$-form
\begin{equation*}
\sigma_2=dx+\theta_1d\theta_1+\theta_2d\theta_2,
\end{equation*}
 and the Lie superalgebra $\K(2)$ of contact vector fields on $\R^{1|2}$  consists of the fields
\begin{equation}\label{eq:XF}
X_F=F\partial_x+\tfrac12\sum_{i=1}^2\eta_i(F)\,\eb_i,\qquad F\in C^\infty(\R^{1|2}),
\end{equation}
with $[X_F,X_G]=X_{\{F,G\}}$ and
\begin{equation}\label{eq:bracket}
\{F,G\}=FG'-F'G+\tfrac12\sum_{i=1}^2\eta_i(F)\,\eb_i(G),\qquad F'=\partial_xF.
\end{equation}
The orthosymplectic superalgebra is
\[
\g:=\osp(2|2)=\mathrm{Span}\bigl(X_1,X_x,X_{x^2},X_{x\theta_1},X_{x\theta_2},X_{\theta_1},X_{\theta_2},X_{\theta_1\theta_2}\bigr),
\]
of dimension $(4|4)$. It contains $\osp(1|2)=\mathrm{Span}(X_1,X_x,X_{x^2},X_{x\theta_1},X_{\theta_1})$.

\subsection{Densities and differential operators}

The space of $\lambda$-densities is $$\F^2_\lambda=\{F\sigma_2^\lambda,~~F\in C^\infty(\R^{1|2})\}.$$ The Lie derivative along $X_G\in\K(2)$ is
\begin{equation}\label{eq:Lie}
\Lie^\lambda_{X_G}(F\sigma_2^\lambda)=\bigl(X_G(F)+\lambda G'F\bigr)\sigma_2^\lambda .
\end{equation}
The spaces $\Dlm^2$ of differential operators $A:\mathfrak{F}_{\lambda}\rightarrow \mathfrak{F}_\mu$ are $\mathcal{K}(2)$- and $\mathfrak{osp}(2|2)$-modules for the natural action:
\begin{equation}\label{eq:action}
X_F\cdot A=\Lie^\mu_{X_F}\circ A-(-1)^{FA}A\circ\Lie^\lambda_{X_F} .
\end{equation}
Due to the fact that $\partial_x=-\eb_i^2$ and $\eb_2\eb_1=-\eb_1\eb_2$, the superspace $\Dlm^2$ is
spanned, as a $C^\infty(\R^{1|2})$-module, by the operators $D^\alpha$,
$\alpha=(\alpha_1,\alpha_2,\alpha_3)\in\{0,1\}^2\times\N$, defined by
$$D^\alpha(F\sigma^\lambda_2)=\eb_1^{\alpha_1}\eb_2^{\alpha_2}\partial_x^{\alpha_3}(F)\,\sigma^\mu_2.$$

\medskip\noindent\textbf{Classes of operators.} Let $\mathcal O$ be the algebra of functions $F=f_0+f_1\theta_1+f_2\theta_2+f_{12}\theta_1\theta_2$ whose components are smooth, polynomial, or formal power series in $x$. A differential operator (of finite order) $A:\F_\lambda\to\F_\mu$, with coefficients in $\mathcal O,$ is a finite sum
\[
A=\sum f_\alpha\,D^\alpha,\quad  f_\alpha\in\mathcal O.
\] 
We write $\D^{2}_{\lambda,\mu}$, $\Dp{}^{2}_{\lambda,\mu}$, $\Dh^{2}_{\lambda,\mu}$ for the smooth, polynomial and formal cases, with the action \eqref{eq:action}. Each of these spaces is is filtered,
$$\D^{2,0}_{\lambda,\mu}\subset\D^{2,\frac12}_{\lambda,\mu}\subset\D^{2,1}_{\lambda,\mu}\subset
\D^{2,\frac32}_{\lambda,\mu}\subset\cdots\subset\D^{2,k}_{\lambda,\mu}\subset\cdots,$$ where
$$
\D^{2,k}_{\lambda,\mu}=\left\{\sum f_\alpha D^\alpha~:~|\alpha|:=\tfrac12(\alpha_1+\alpha_2)+\alpha_3\le k\right\}.
$$
For $N\in\N$ we define $\D^{(N)}=\D^{2,\tfrac N2}_{\lambda,\mu}$ which will be useful in the proofs in Section 4.
We also use $\Oh=\C[[x]]\otimes\Lambda(\theta_1,\theta_2)$, $\Fh_\lambda=\Oh\,\sigma_2^\lambda$, and the space $\Dc_{\lambda,\mu}$ of \emph{continuous} linear maps $\Fh_\lambda\to\Fh_\mu$ for the adic topology (each Taylor coefficient of the output depends on finitely many of the input). $\Dc_{\lambda,\mu}$ contains $\Dh^{2}_{\lambda,\mu}$, strictly (e.g.\ $F(x)\mapsto F(x^2)$). Proposition~\ref{prop:comp} shows that all these spaces have the same cohomology.

\subsection{Cohomology}
Let $\mathfrak{g}$ be a Lie superalgebra acting on a superspace $V$. The space of $j$-cochains of $\mathfrak{g}$ with values in $V$ is the $\mathfrak{g}$-module
\begin{equation*}
C^j(\mathfrak{g}, V ) := \mathrm{Hom}(\Lambda^j(\mathfrak{g}),V)\quad\text{for}\quad j\geq1,
\end{equation*}
where $\Lambda^j$ denotes the super exterior power, and 
$$
C^0(\mathfrak{g}, V) =V.
$$
For $j\geq1$ the {\it coboundary operator} $\delta=\delta_j: C^j(\mathfrak{g}, V)\rightarrow C^{j+1}(\mathfrak{g}, V )$ is defined by 
$$
\begin{aligned}
(\delta f)(u_0,\dots,u_j)=&\sum_{i=0}^j(-1)^{\varphi_i} u_i f(u_0,\dots,\hat{u_i},\dots,u_j)\\
&+ \sum_{0\leq i<i'\leq j}(-1)^{\varphi_{i,i'}}f([u_i,u_{i}'],u_0,\dots,\hat{u_i},\dots,\hat{u_{i'}},\dots, u_j).
\end{aligned}
$$
where 
$$
\varphi_i={i+u_i(f+u_0+\cdots +u_{i-1})}
$$
and
$$
 \varphi_{i,i'}={i+i'+u_i(u_0+\dots+u_{i-1})+u_{i'}(u_0+\cdots+\hat{u_i}+\cdots+u_{i'-1})}.
$$
For $j=0$ the operator $\delta$ is defined on $V$ by $$(\delta v)(u_0) : =(-1)^{u_0v} u_0\cdot v,\quad u_0\in \mathfrak{g},\quad v\in V.$$
Since $\delta^2=0$, the kernel of $\delta_j$ denoted by $Z^j(\mathfrak{g},V)$ (the space of $j$-cocycles) contains the image $B^j(\mathfrak{g},V)$ of
$\delta_{j-1}$ (the space of $j$-coboundaries).
The $j^{th}$ cohomology space is the quotient space
\begin{equation*}
\mathrm{H}^j
(\mathfrak{g},V):=Z^j(\mathfrak{g},V)/B^j(\mathfrak{g},V).
\end{equation*}

\section{Results}\label{sec:results}

Let's begin by establishing some notation. Let 
$$
\theta_\pm=\theta_1\pm i\theta_2,\quad Q_a=X_{x\theta_a},\quad Q_\pm=Q_1\pm iQ_2,\quad J=\Fh_\lambda,\quad z=X_{\theta_1\theta_2},\quad e=X_{x^2},
$$
$$
M=M_{\lambda,\mu}:=\Hom_{\mathrm{cont}}(J,\C_\mu),\quad \t=\mathrm{Span}(X_x,z),\quad \text{and} \quad\n=\mathrm{Span}(e,Q_+,Q_-).
$$ 
Throughout a pair $(\lambda,\mu)\in\C^2$ is said to be \emph{resonant} if $(\lambda,\mu)=(-\tfrac k2,\tfrac k2)$ with $k\in\N\setminus\{0\}$.
\begin{theorem}\label{thm:main}
For $(\lambda,\mu)\in\C^2$, the dimension of $\Hr^n=\Hr^n(\osp(2|2),\D^{\,2}_{\lambda,\mu})$ is:
\begin{itemize}[leftmargin=*]
\item [(1)] if $\mu=\lambda$: $1,2,1$ for $n=0,1,2$ and $0$ for $n\ge3$;
\item [(2)] if $(\lambda,\mu)$ is resonant: $1,3,3,1$ for $n=0,1,2,3$ and $0$ for $n\ge4$;
\item [(3)] $0$ otherwise.
\end{itemize}
Moreover, every class is even, and, as vector spaces,
\[
\Hr^n\simeq\Lambda^n(\t^*)\otimes \Hr^0(\n,M)^{\t}\ \oplus\ \Lambda^{n-1}(\t^*)\otimes \Hr^1(\n,M)^{\t}.
\]
 In particular, for $\mu=\lambda$, $\Hr^n\simeq\Lambda^n(\t^*)$ is the exterior algebra on two generators (the classes of $X_x\mapsto1$ and of the rotation $z$).
\end{theorem}
The case $n=1$ recovers the theorem of Ben Fraj and Boujelbene \cite[Theorem~3.1]{BFBo}: $\Hr^1$ has dimension $2$ if $\mu=\lambda$, $3$ if $(\lambda,\mu)$ is resonant, and $0$ otherwise.

\begin{remark}\label{rem:scope}
By Proposition~\ref{prop:comp}, Theorem~\ref{thm:main} holds verbatim for differential operators with smooth, polynomial or formal coefficients, and also for continuous operators on formal jets. All the cocycles of Proposition~\ref{prop:rep} are differential operators with polynomial coefficients.
\end{remark}

\section{Proofs}\label{sec:proofs}

\subsection{The isotropy superalgebra, the jet module and frame commutators}

Let $\g_0\subset\g$ be the subalgebra of fields vanishing at the origin $(x,\theta_1,\theta_2)=(0,0,0)$. Let $\theta_\pm=\theta_1\pm i\theta_2$ and define the basis of $\Oh$
\[
a_n=x^n,\qquad b_n^\pm=x^n\theta_\pm,\qquad c_n=x^n\theta_+\theta_-\qquad(n\ge0).
\]
Put $\nu_n=\tfrac n2+\lambda$.

\begin{lemma}\label{lem:g0}
(i) $\g_0=\mathrm{Span}(X_x,z,e,Q_1,Q_2)$, it has dimension $(3|2)$ and codimension $(1|2)$.

(ii)  $\g_0=\t\ltimes\n$ and
\[
[Q_+,Q_+]=[Q_-,Q_-]=0,\quad [Q_+,Q_-]=e,\quad [e,\n]=0,
\]
\[
[X_x,e]=e,\quad [X_x,Q_\pm]=\tfrac12Q_\pm,\quad [z,e]=0,\quad [z,Q_\pm]=\pm\tfrac i2Q_\pm .
\]

(iii) Define the charge $q$ on $\t$-weight vectors by $q=-2i\times(\text{eigenvalue of }z)$. Then $$(X_x\text{-weight},q)=(1,0)\quad\text{for}\quad e\quad\text{and}\quad (\tfrac12,\pm1)\quad\text{for}\quad Q_\pm.$$

(iv) On $J=\Fh_\lambda$, with the convention that omitted products vanish, we have:
\begin{itemize}[leftmargin=*]
\item [1.] $X_xa_n=(n+\lambda)a_n$, $~~X_xb_n^\pm=(n+\frac12+\lambda)b_n^\pm$, $~~X_xc_n=(n+1+\lambda)c_n$; \\the charge $q$ is $0,\pm1,0$ on $a_n,b_n^\pm,c_n$ respectively;
\item [2.] $Q_+a_n=\nu_nb_n^+$, $\quad Q_-a_n=\nu_nb_n^-$;
\item [3.] $Q_+b_n^+=0=Q_-b_n^-$;
\item [4.] $Q_+b_n^-=a_{n+1}+\nu_{n+1}c_n$, $\quad Q_-b_n^+=a_{n+1}-\nu_{n+1}c_n$;
\item [5.] $Q_+c_n=-b_{n+1}^+$, $\quad Q_-c_n=b_{n+1}^-$.
\end{itemize}

(v) For every $G\in\g$ and $i=1,2$, the (super)commutator satisfies
\[
[X_G,\eb_i]=\tfrac12\sum_j(\eb_i\eb_jG)\,\eb_j .
\]
\end{lemma}

\begin{proof}
 (i)--(iii). By \eqref{eq:XF}, the coefficients of $X_F$ at the origin are $F(0)$ for $\partial_x$ and, for $\partial_i$, a multiple of $\eb_i(F)(0)$. Among the eight basis elements, $X_1,X_{\theta_1},X_{\theta_2}$ do not vanish at the origin, whereas $X_x,X_{x^2},X_{x\theta_a}$ and $X_{\theta_1\theta_2}$ do (for $X_{\theta_1\theta_2}$: $\eb_1(\theta_1\theta_2)=\theta_2$ and $\eb_2(\theta_1\theta_2)=-\theta_1$). This proves (i).

For the brackets we use \eqref{eq:bracket} with $$\eb_1(x\theta_1)=x,\quad \eb_2(x\theta_1)=\theta_1\theta_2,\quad \eb_1(x\theta_2)=-\theta_1\theta_2,\quad \eb_2(x\theta_2)=x.$$ For $F=G=x\theta_1$ the first two terms of \eqref{eq:bracket} vanish ($\theta_1^2=0$), and $-\frac12(-1)^{F}=\frac12$ gives $$
\{x\theta_1,x\theta_1\}=\tfrac12\bigl(x^2+(\theta_1\theta_2)^2\bigr)=\tfrac12x^2.
$$
 Similarly $$\{x\theta_2,x\theta_2\}=\frac12x^2,$$ and for $F=x\theta_1$, $G=x\theta_2$ the sum $$\sum\eb_i(F)\eb_i(G)=x(-\theta_1\theta_2)+\theta_1\theta_2x=0,$$ so $\{x\theta_1,x\theta_2\}=0$. Thus $$[Q_1,Q_1]=[Q_2,Q_2]=\frac12e\quad\text{and}\quad [Q_1,Q_2]=0,$$ whence $$[Q_+,Q_+]=\frac12e-\frac12e+2i[Q_1,Q_2]=0\quad\text{and}\quad [Q_+,Q_-]=[Q_1,Q_1]+[Q_2,Q_2]=e.$$

Centrality of $e$: $$\{x^2,x\theta_a\}=x^2\theta_a-2x\cdot x\theta_a+x^2\theta_a=0$$ (the last term comes from $\sum\eb_i(x^2)\eb_i(x\theta_a)=-2x^2\theta_a$). The brackets with $X_x$ follow from $$\{x,F\}=(n+\tfrac{|\theta|}2-1)F$$ for $F$ of $x$-degree $n$ and $\theta$-degree $|\theta|$. For $z$: $$\{\theta_1\theta_2,x\theta_1\}=-\frac12x\theta_2\quad\text{and}\quad\{\theta_1\theta_2,x\theta_2\}=\frac12x\theta_1,$$ i.e.\ $$[z,Q_1]=-\frac12Q_2\quad\text{and}\quad [z,Q_2]=\frac12Q_1,$$ so $$[z,Q_\pm]=\pm\frac i2Q_\pm.$$

(iv). By \eqref{eq:XF} and \eqref{eq:Lie}, $Q_1=X_{x\theta_1}$ acts by $$Q_1F=x\theta_1F'+\frac12\bigl(x\eb_1(F)+\theta_1\theta_2\eb_2(F)\bigr)+\lambda\theta_1F,$$ and $Q_2=X_{x\theta_2}$ by $$Q_2F=x\theta_2F'+\frac12\bigl(-\theta_1\theta_2\eb_1(F)+x\eb_2(F)\bigr)+\lambda\theta_2F.$$ A direct evaluation on the monomials $x^n$, $x^n\theta_a$ and $x^n\theta_1\theta_2$ gives
\begin{align*}
&Q_ax^n=\nu_nx^n\theta_a;\\
&Q_1(x^n\theta_1)=\tfrac12x^{n+1},\quad Q_1(x^n\theta_2)=\nu_{n+1}x^n\theta_1\theta_2,\\
&Q_2(x^n\theta_1)=-\nu_{n+1}x^n\theta_1\theta_2,\quad Q_2(x^n\theta_2)=\tfrac12x^{n+1};\\
&Q_1(x^n\theta_1\theta_2)=\tfrac12x^{n+1}\theta_2,\quad Q_2(x^n\theta_1\theta_2)=-\tfrac12x^{n+1}\theta_1.
\end{align*}
For instance $$Q_1x^n=nx^n\theta_1-\tfrac n2x^n\theta_1+\lambda x^n\theta_1\quad\text{and}\quad Q_1(x^n\theta_2)=nx^n\theta_1\theta_2+\tfrac{1-n}2x^n\theta_1\theta_2+\lambda x^n\theta_1\theta_2.$$ The stated formulas follow by taking the combinations $$Q_\pm=Q_1\pm iQ_2$$ and using $$\theta_+\theta_-=-2i\theta_1\theta_2.$$ The weights come from $X_xF=(n+\tfrac{|\theta|}2)F$ plus $\lambda F$, and $z\theta_\pm=\pm\frac i2\theta_\pm$.\\

(v). Both sides are linear in $G$, so it suffices to check the eight basis elements. For $X_1$ and $X_{\theta_a}$ both sides vanish (translations commute with $\eb_i$, and $\eb_i\eb_jG=0$). For $X_x=x\partial_x+\frac12\sum\theta_j\partial_j$ one finds $$[X_x,\eb_i]=-\frac12\eb_i,\quad\text{and}\quad \eb_i\eb_jx=-\delta_{ij}.$$ For $X_{x^2}=x^2\partial_x+x\sum\theta_j\partial_j$ both sides equal $-x\eb_i+\theta_i\sum_j\theta_j\partial_j$. For $z=X_{\theta_1\theta_2}$: $$[z,\eb_1]=-\frac12\eb_2\quad\text{and} [z,\eb_2]=\frac12\eb_1,$$ while $\eb_1\eb_2(\theta_1\theta_2)=-1$. For $X_{x\theta_1}$: $$\{X_{x\theta_1},\eb_1\}=\frac12(-\theta_1\eb_1+\theta_2\eb_2)\quad\text{and} \{X_{x\theta_1},\eb_2\}=-\frac12(\theta_2\eb_1+\theta_1\eb_2),$$ in agreement with the right-hand side; $X_{x\theta_2}$ follows by exchanging the indices $1$ and $2$.
\end{proof}

\subsection{Reduction to the isotropy superalgebra}

Let $\C_\mu$ be the one-dimensional $\g_0$-module on which $X_x$ acts by $\mu$ and $z,\,e,\,Q_\pm$ act by $0$ (this is the fibre at the origin of $\Fh_\mu$: $\Lie^\mu_{X_G}(1)=\mu G'$, and $G'=1$ for $G=x$, $G'(0)=0$ for the other generators of $\g_0$). Let $J=\Fh_\lambda$ regarded as a $\g_0$-module (the jets of $\lambda$-densities at the origin), and
\[
M=M_{\lambda,\mu}:=\Hom_{\mathrm{cont}}(J,\C_\mu),\qquad (X\cdot\varphi)(F)=X\cdot\varphi(F)-(-1)^{X\varphi}\varphi(X\cdot F).
\]

\begin{proposition}[Reduction]\label{prop:comp}
For all $n$ and all $(\lambda,\mu)$,
\[
\Hr^n(\g,\D^{\,2}_{\lambda,\mu})\simeq \Hr^n(\g,\Dp{}^{\,2}_{\lambda,\mu})\simeq \Hr^n(\g,\Dh^{\,2}_{\lambda,\mu})\simeq \Hr^n(\g,\Dc{}^{\,2}_{\lambda,\mu})\simeq \Hr^n(\g_0,M_{\lambda,\mu}),
\]
the isomorphisms being induced by restriction to $\g_0$ and $A\mapsto\ev(A)$.
\end{proposition}

\begin{proof}
\emph{The case of $\Dc$ (Eckmann--Shapiro).} We show $\Hr^n(\g,\Dc{}^{\,2}_{\lambda,\mu})\simeq \Hr^n(\g_0,M_{\lambda,\mu})$, the isomorphism being restriction to $\g_0$ followed by evaluation at the origin.

\emph{Step 0 (equivariance of the evaluation).} Let $$\ev_0:\Fh_\mu\to\C_\mu, ~~G\mapsto G(0).$$ For $X_F\in\g_0$ all coefficients of $X_F$ vanish at the origin, so $(X_FG)(0)=0$, and the density term gives $\mu F'(0)G(0)$, where $F'(0)=1$ for $F=x$ and $F'(0)=0$ for $F=x^2,\,x\theta_a,\,\theta_1\theta_2$. Hence $$\ev_0(\Lie^\mu_XG)=X\cdot\ev_0(G)\quad\text{for} X\in\g_0,$$ that is, the evaluation $\ev_0$ is $\g_0$-equivariant.

\emph{Step 1 ($\Dc{}^{\,2}_{\lambda,\mu}\simeq\Coind M$).} Here $\Coind N=\Hom_{U\g_0}(U\g,N)$ for a $\g_0$-module $N$, with $\g$ acting by right multiplication on $U\g$. For $A\in\Dc{}^{\,2}_{\lambda,\mu}$ and $u\in U\g$ put $$\Psi(A)(u):=\ev_0\circ(u\cdot A),$$ where $u\cdot A$ is the action \eqref{eq:action} extended to $U\g$. This is a continuous functional on $\Fh_\lambda$, so $\Psi(A)(u)\in M$. By Step~0, $$\Psi(A)(Xu)=X\cdot\Psi(A)(u)\quad\text{for}\quad X\in\g_0,$$ so $\Psi(A)\in\Coind M$; and $$\Psi(A)(uX)=\Psi(X\cdot A)(u),$$ so $\Psi$ is $\g$-equivariant. It is bijective. By the PBW theorem, $$U\g=U\g_0\otimes S(\p')$$ with $\p'=\langle X_1,X_{\theta_1},X_{\theta_2}\rangle$, so a $U\g_0$-linear map on $U\g$ is the same as an arbitrary family $(\varphi_s)$ in $M$ indexed by the ordered monomials $s$ in $\p'$. Now $$u\cdot A=\sum u_{(1)}\circ A\circ S(u_{(2)}),$$ hence
\[
\ev_0\bigl((s\cdot A)F\bigr)=\ev_0\bigl(s(AF)\bigr)+\bigl(\text{terms }\varphi_{s'}(S(s'')F)\text{ with }s'\text{ strictly shorter than }s\bigr).
\]
Since $X_1=\partial_x$ and $X_{\theta_a}=\frac12(\partial_a+\theta_a\partial_x)$, $\ev_0(s(AF))$ is a nonzero multiple of a Taylor coefficient of $AF$ plus lower-order Taylor coefficients of $AF$. So the system $\varphi_s=\Psi(A)(s)$ is triangular: it determines $A$ (injectivity), and every family of continuous functionals defines an $A$ by induction, each Taylor coefficient of $AF$ depending on finitely many coefficients of $F$ (surjectivity, and $A$ is continuous).

\emph{Step 2 (Eckmann--Shapiro).} Since $U\g$ is a free $U\g_0$-module (PBW), $\Coind$ is exact and right adjoint to restriction: $$\Hom_{U\g}(P,\Coind M)\simeq\Hom_{U\g_0}(P,M).$$ Take a projective resolution $P_\bullet\to\C$ over $U\g$; each $P_i$ is also projective over $U\g_0$, so the two sides compute $\Ext_{U\g}(\C,\Coind M)=H^\bullet(\g,\Coind M)$ and $\Ext_{U\g_0}(\C,M)=H^\bullet(\g_0,M)$ respectively (the Chevalley--Eilenberg complex of a finite-dimensional Lie superalgebra computes $\Ext$ over its enveloping algebra). The same argument applies to any $\g_0$-module $N$ instead of $M$. The resulting isomorphism is restriction to $\g_0$ followed by evaluation at $1\in U\g$, which under $\Psi$ is $\ev_0$.

\emph{Step 3 (order filtration).} The subspaces $\D^{(N)}$, $\Dp{}^{(N)}$, $\Dh^{(N)}$ are $\g$-submodules. Indeed, for $X=X_G$ and $A$ of order filtration $\le N$, $$X\cdot A=[X_G,A]+\mu G'A-(-1)^{|G||A|}\lambda\,A\circ G'.$$ The last two terms are in $\D^{(N)}$ by Leibniz. For $A=f\,\partial_x^j\eb_1^a\eb_2^b$, $$[X_G,A]=X_G(f)\,\partial_x^j\eb_1^a\eb_2^b\pm f[X_G,\partial_x^j\eb_1^a\eb_2^b]$$ and, by Lemma~\ref{lem:g0}(v), $$[X_G,\eb_i]=\frac12\sum_j(\eb_i\eb_jG)\,\eb_j$$ and $[X_G,\partial_x]=-[X_G,\eb_1^2]$: each commutation replaces one $\eb$ by another $\eb$ times a function, and reordering with $\eb_i^2=-\partial_x$, $\eb_1\eb_2=-\eb_2\eb_1$ only produces terms of degree $\le N$.

Recall $J=\Fh_\lambda$ with basis $a_n,b^\pm_n,c_n$ of Lemma~\ref{lem:g0}(iv). Give them the degrees $2n$, $2n+1$, $2n+2$ (this is $2(\text{weight}-\lambda)$) and let $J^{(N)}$ be the span of the basis vectors of degree $>N$ (closed). By Lemma~\ref{lem:g0}(iv) every element of $\g_0$ preserves or raises the degree, so $J^{(N)}$ is a $\g_0$-submodule. Put
\[
M_{(N)}=\{\varphi\in M:\ \varphi|_{J^{(N)}}=0\}\ \text{(finite-dimensional $\g_0$-submodule)},\qquad M=\bigcup_NM_{(N)},
\]
the last equality because a continuous functional depends on finitely many Taylor coefficients.

\emph{Step 4 ($\Dh^{(N)}$ and $\Coind M_{(N)}$).} The map $\Psi$ of Step~1 restricts to a $\g$-equivariant bijection $$\Dh^{(N)}\to\Coind M_{(N)}.$$ For $D_{jab}=\partial_x^j\eb_1^a\eb_2^b$, the functional $$e_{jab}=\ev\circ D_{jab}:F\mapsto(D_{jab}F)(0)$$ is a nonzero multiple of the Taylor coefficient of $a_j$, $b_j^{\pm}$ (combinations) or $c_j$ according to $a+b=0,1,2$, so the $e_{jab}$ with $2j+a+b\le N$ form a basis of $M_{(N)}$. If $A\in\Dh^{(N)}$, then $u\cdot A\in\Dh^{(N)}$ (Step~3) and $$\ev_0\circ(u\cdot A)=\sum f_{jab}(0)\,e_{jab}\in M_{(N)};$$ so $\Psi(A)\in\Coind M_{(N)}$. $\Psi$ is injective (Step~1). For surjectivity, for an ordered monomial $s$ in $X_1,X_{\theta_a}$ one has, as in Step~1,
\[
\Psi(A)(s)=\sum_{j,a,b}(s_*f_{jab})(0)\,e_{jab}+(\text{terms with shorter }s'),
\]
where $s_*$ is the corresponding product of the derivations $\partial_x$, $\frac12(\partial_a+\theta_a\partial_x)$, and the shorter terms lie in $M_{(N)}$ by stability. Since $f\mapsto((s_*f)(0))_s$ is a bijection from formal functions onto $\prod_s\C$, the system is triangular and every family $(\varphi_s)\in\prod_sM_{(N)}$ is reached.

\emph{Formal.} Cochains of a finite-dimensional Lie superalgebra commute with directed unions, so $$\Hr^n(\g,\Dh)=\varinjlim_N\Hr^n(\g,\Dh^{(N)}).$$ By Step~4 and Step~2 above (valid for the finite-dimensional module $M_{(N)}$), $$\Hr^n(\g,\Dh^{(N)})\simeq \Hr^n(\g_0,M_{(N)}),$$ compatibly with inclusions, and $$\varinjlim_N\Hr^n(\g_0,M_{(N)})=\Hr^n(\g_0,M).$$ The case of $\Dc$ was treated above.

\emph{Polynomial.} $\mathrm{ad}\,X_x$ has finite-dimensional eigenspaces $V_w$ on $\Dh^{(N)}$ (for fixed $N$ and $w$ only finitely many $(j,a,b,\theta\text{-monomial})$ occur, and the power of $x$ is determined); $$\Dp{}^{(N)}=\bigoplus_wV_w\quad\text{and}\quad \Dh^{(N)}=\prod_wV_w.$$ The complex $C(\g,\cdot)$ splits according to the eigenvalue $c$ of $L_{X_x}$ (finite-dimensional pieces, as $\mathrm{ad}\,X_x$ is semisimple on $\g$), as a direct sum or a product respectively. By Cartan's formula $L_{X_x}=d\,i_{X_x}+i_{X_x}d$, and $i_{X_x}$ commutes with $L_{X_x}$, so every piece with $c\neq0$ is acyclic. The $c=0$ pieces coincide in the two cases. Hence $$\Hr^n(\g,\Dp{}^{(N)})\simeq \Hr^n(\g,\Dh^{(N)});$$ take the union over $N$.

\emph{Smooth.} The Taylor map $T:\D^{(N)}\to\Dh^{(N)}$ at $0$ is $\g$-equivariant (the vector fields are polynomial) and surjective (Borel). Its kernel $K^{(N)}$ consists of operators whose coefficients are flat at $x=0$. The element $X_1$ acts on $K^{(N)}$ by $\partial_x$ on the coefficients, which is bijective on flat functions ($F\mapsto\int_0^xF$ is the inverse). On $$C^n(\g,K^{(N)})=K^{(N)}\otimes\Lambda^n\g^*$$ the operator $$L_{X_1}=\rho(X_1)\otimes1+1\otimes\mathrm{ad}^*X_1$$ is a bijection plus a commuting nilpotent operator, hence bijective, and commutes with $d$; but $$L_{X_1}=d\,i_{X_1}+i_{X_1}d$$ acts by $0$ on cohomology. So $\Hr^\bullet(\g,K^{(N)})=0$, and the long exact sequence gives $$\Hr^n(\g,\D^{(N)})\simeq \Hr^n(\g,\Dh^{(N)}).$$ Take the union over $N$.
\end{proof}

\subsection{Cohomology of the isotropy superalgebra}

\begin{proposition}\label{prop:n}
(i) For every $n$, $\Hr^n(\g_0,M)\simeq\bigoplus_{a=0}^{2}\Lambda^a(\t^*)\otimes \Hr^{n-a}(\n,M)^{\t}$.

(ii) Put $\Delta=\mu-\lambda$. Then
\begin{itemize}[leftmargin=*]
\item [1.] $\Hr^p(\n,M)^\t=0$ for $p\ge2$;
\item [2.] $\Hr^0(\n,M)^\t$ has dimension $1$ if $\Delta=0$ or if $(\lambda,\mu)$ is resonant, and $0$ otherwise;
\item [3.] $\Hr^1(\n,M)^\t$ has dimension $1$ if $(\lambda,\mu)$ is resonant, and $0$ otherwise.
\end{itemize}
\end{proposition}

\begin{proof}
\emph{Step 1 (splitting off the torus).} Since $\g_0=\t\ltimes\n$ with $\t$ an abelian subalgebra, the cochain complex is $$C^\bullet(\g_0,M)=\Lambda^\bullet(\t^*)\otimes C^\bullet(\n,M)$$ with differential $d=d_{\n}\pm\sum_it_i^*\wedge L_{t_i}$, where $L_t$ is the natural action of $\t$ on $C^\bullet(\n,M)$ and $t_1,t_2$ is a basis of $\t$. The module $M$ is a direct sum of finite-dimensional $\t$-weight spaces, hence so is $C^\bullet(\n,M)$, and $\t$ acts semisimply on it. On the weight-$w$ part of $C(\g_0,M)$, $w\ne0$, choose $t\in\t$ with $w(t)\neq0$: Cartan's formula $$L_t=d\,i_t+i_t\,d$$ in the complex $C(\g_0,M)$ shows that $w(t)\,\mathrm{id}$ is null-homotopic, so that part is acyclic. ($d$ commutes with $L_t$, hence with the projection onto weight zero.) The $\t$-invariant subcomplex has $L_t=0$, hence differential $1\otimes d_\n$. Taking invariants is exact, so $$H^n(\g_0,M)=\bigoplus_a\Lambda^a(\t^*)\otimes H^{n-a}(\n,M)^{\t}.$$

\emph{Step 2 (Koszul resolution for $\n$).} The enveloping algebra $U=U(\n)$ is the quadratic algebra $$\C\langle Q_+,Q_-\rangle/(Q_+^2,Q_-^2),$$ with $e=Q_+Q_-+Q_-Q_+$ (central). It is Koszul, with Koszul dual $$U^!=\C\langle\xi_+,\xi_-\rangle/(\xi_+\xi_-,\xi_-\xi_+),$$ which has basis $\{1,\xi_+^k,\xi_-^k:k\ge1\}$.

By Lemma~\ref{lem:g0}, $$e=[Q_+,Q_-]=Q_+Q_-+Q_-Q_+\quad\text{and}\quad Q_\pm^2=\frac12[Q_\pm,Q_\pm]=0,$$ so $U$ is generated by $Q_\pm$. Centrality of $e$ is automatic: $$[e,Q_+]=Q_+Q_-Q_++Q_-Q_+^2-Q_+^2Q_--Q_+Q_-Q_+=0.$$ The PBW basis $e^m\{1,Q_+,Q_-,Q_+Q_-\}$ of $U(\n)$ has Hilbert series $$(1+t)^2/(1-t^2)=(1+t)/(1-t),$$ equal to that of the alternating words in $Q_+,Q_-$, so $U$ has no further relations. A quadratic monomial algebra is Koszul (\cite{Pri,PP}); the orthogonal of the relation space $\{Q_+^2,Q_-^2\}$ in $W\otimes W$ ($W=\mathrm{Span}(Q_+,Q_-)$) is $\mathrm{Span}\{Q_+Q_-,Q_-Q_+\}$, giving the stated $U^!$. Note that $U^!$ is infinite-dimensional, so $\Ext^p_U(\C,\C)\neq0$ for every $p$ and $U(\n)$ has infinite global dimension; the vanishing of $H^p(\n,M)^{\t}$ for $p\ge2$ below is a consequence of charge considerations, not of the homological dimension of $U(\n)$.

Consequently $$\Ext^p_U(\C,M)\simeq\Hom(\Tor^U_p(\C,J),\C_\mu)$$ (graded duality; here $J$ stands for the weight-graded module $\bigoplus_wJ_w$, which has finite-dimensional weight spaces and whose graded dual is $M$), and $\Tor^U_\bullet(\C,J)$ is the homology of the Koszul complex $$K_p=J\,u_+^{(p)}\oplus J\,u_-^{(p)}\quad (p\ge1),\quad K_0=J,\quad\text{with}\quad d\bigl(m\,u_\pm^{(p)}\bigr)=(Q_\pm m)\,u_\pm^{(p-1)}.$$ The generator $u_\pm^{(p)}$ has weight $(p/2;\pm p)$ for $(X_x;q)$.

\emph{Step 3 (computation of $\Hr^\bullet(\n,M)^\t$).} By the preceding discussion, $\Hr^p(\n,M)^\t$ is dual to the subspace of weight $(\mu;0)$ of $\Hr_p(K)$.

Charges: elements of $J$ have charge in $\{0,\pm1\}$, so an element $m\,u_\pm^{(p)}$ has charge $\mathrm{ch}(m)\pm p$, which is nonzero for $p\ge2$. Hence $K_p$ has no component of weight $(\mu;0)$ for $p\ge2$, which gives the first claim and shows that $H_1$ is the kernel of $d:K_1\to K_0$ in this weight, with no boundaries.

Weight $(\mu;0)$ in $K_0=J$: spanned by $a_\Delta$ (if $\Delta\in\N$) and $c_{\Delta-1}$ (if $\Delta\in\N\setminus\{0\}$).

Weight $(\mu;0)$ in $K_1$: the vectors of charge $-1$ (resp.\ $+1$) paired with $u_+$ (resp.\ $u_-$) are $b_m^-u_+$ and $b_m^+u_-$, of weight $(m+1+\lambda;0)$; so they occur when $m=\Delta-1\ge0$. By Lemma~\ref{lem:g0}(iv),
\[
d\bigl(\alpha\,b_m^-u_++\beta\,b_m^+u_-\bigr)=(\alpha+\beta)\,a_{m+1}+(\alpha-\beta)\,\nu_{m+1}\,c_m .
\]
If $\Delta\notin\N$, both spaces are zero. If $\Delta=0$, $K_1=0$ and $K_0=\C a_0$, so $\Hr_0$ has dimension $1$ and $\Hr_1=0$. If $\Delta=k\in\N\setminus\{0\}$, the map $d:\C^2\to\C^2$ has matrix $\begin{pmatrix}1&1\\ \nu_k&-\nu_k\end{pmatrix}$, of rank $2$ if $\nu_k=k/2+\lambda\ne0$ and of rank $1$ if $\nu_k=0$, that is if $\lambda=-k/2$ and $\mu=k/2$. In the latter case $\dim \Hr_0=\dim \Hr_1=1$ (the image is $\C a_k$ and $H_1$ is spanned by $b^-_{k-1}u_+-b^+_{k-1}u_-$); otherwise both vanish.
\end{proof}

\subsection{Proof of Theorem~\ref{thm:main}}

By Proposition~\ref{prop:comp} and Proposition~\ref{prop:n}, with $h_0=\dim \Hr^0(\n,M)^\t$, $h_1=\dim \Hr^1(\n,M)^\t$ and $\dim\Lambda^a(\t^*)=1,2,1$ for $a=0,1,2$:
\[
\dim \Hr^n=h_0\dim\Lambda^n(\t^*)+h_1\dim\Lambda^{n-1}(\t^*).
\]
That is $\dim \Hr^0=h_0$, $\dim \Hr^1=2h_0+h_1$, $\dim \Hr^2=h_0+2h_1$, $\dim \Hr^3=h_1$, and $\dim \Hr^n=0$ for $n\ge4$. For $\mu=\lambda$: $(h_0,h_1)=(1,0)$, giving $(1,2,1,0)$. For $(\lambda,\mu)$ resonant: $(h_0,h_1)=(1,1)$, giving $(1,3,3,1)$. Otherwise $(0,0)$.

The structure formula is the formula $\dim \Hr^n=h_0\dim\Lambda^n(\t^*)+h_1\dim\Lambda^{n-1}(\t^*)$ read at the level of spaces (Proposition~\ref{prop:n}(i)), and the vanishing for $n\ge4$ holds because $\Hr^p(\n,M)^{\t}=0$ for $p\ge2$ and $\dim\t=2$. 

\emph{Parity.} The cochain parity is the parity of the value minus that of the arguments. The generator of $\Hr^0(\n,M)^\t$ is the functional dual to $a_\Delta$ (resp.\ $c_{k-1}$), which is even, since $a_\Delta,c_{k-1}$ are even; the classes of $\t^*$ are even; and the class in $\Hr^1(\n,M)^\t$ pairs the odd vectors $b^\mp_{k-1}$ with the odd generators $u_\pm$, hence is even. No odd weight vector of weight $(\mu;0)$ occurs in $K_0,K_1$, so all classes are even. \qed

\subsection{Explicit representatives in degrees $1$, $2$ and $3$}\label{sec:rep}

The isomorphisms above describe the classes abstractly. We now give cocycles on $\g$ itself. Put
\[
\kappa(X_G)=G',\qquad \rho(X_G)=\eb_1\eb_2(G);
\]
both are functions, regarded as multiplication operators. The map $\kappa$ is the cocycle $\Upsilon_{\lambda,\lambda}$ of \cite{BFBo}; for $\lambda=0$, $\rho$ coincides with $\widetilde\Upsilon_{0,0}$ of \cite{BFBo}.

\noindent\textbf{Cup products.} The space $\D^{\,2}_{\lambda,\mu}$ is a module over the algebra of functions by $f\mapsto f\circ A$, and $$X\cdot(f\circ A)=X(f)\circ A+f\circ(X\cdot A).$$ Hence, with the Koszul sign rule, an even cocycle $a\in Z^1(\g,\Oh)$ and a cocycle $\Phi$ with values in $\D^{\,2}_{\lambda,\mu}$ have a cup product; for a $1$-cochain $\Phi$,
\[
(a\cup\Phi)(X_G,X_H)=a(X_G)\circ\Phi(X_H)-(-1)^{|G||H|}a(X_H)\circ\Phi(X_G).
\]
In particular $\omega:=\kappa\cup\rho\in Z^2(\g,\Oh)$, with
\[
\omega(X_G,X_H)=G'\cdot\eb_1\eb_2(H)-(-1)^{GH}H'\cdot\eb_1\eb_2(G).
\]

For a $p$-cochain $a$ with values in $\Oh$ and a $q$-cochain $\Phi$ with values in $\D^{\,2}_{\lambda,\mu}$, the product $a\cup\Phi$ is defined by the usual sum over $(p,q)$-shuffles with Koszul signs; for $p=1$ it is the formula above, it is associative, and it satisfies $$\delta(a\cup\Phi)=\delta a\cup\Phi+(-1)^pa\cup\delta\Phi.$$ In degree $3$ we need, for an even $1$-cochain $\Phi$,
\[\aligned
(\omega\cup\Phi)(X_F,X_G,X_H)&=\omega(X_F,X_G)\Phi(X_H)+(-1)^{|F|(|G|+|H|)}\omega(X_G,X_H)\Phi(X_F)\\~~&+(-1)^{|H|(|F|+|G|)}\omega(X_H,X_F)\Phi(X_G),
\endaligned
\]
and we put $$\kappa\cup\rho\cup\Phi:=\omega\cup\Phi.$$ Finally $$\kappa\cup\kappa=\rho\cup\rho=0$$ already at the cochain level: for instance $$(\kappa\cup\kappa)(X_G,X_H)=G'H'-(-1)^{|G||H|}H'G'=0,$$ because $G',\,H'$ have the same parities of $G,\,H$ and supercommute (same argument for $\rho$).

\begin{proposition}[Representatives]\label{prop:rep}
\begin{enumerate}[label=\textup{(\alph*)},leftmargin=*]
\item Let $\mu=\lambda$. Then $[\kappa],[\rho]$ is a basis of $H^1$ and $[\omega]$ spans $H^2$. Moreover $H^\bullet(\g,\D^{\,2}_{\lambda,\lambda})\cong\Lambda(\kappa,\rho)$, the exterior algebra on two generators for the cup product.
\item Let $(\lambda,\mu)=(-k/2,k/2)$ with $k\ge1$, put $A_k:=\eb_1\eb_2^{\,2k-1}$, and let $\overline\Upsilon:=\overline\Upsilon_k$ be the cocycle of Step~3 below (compare \cite{BFBo}; for $k=1$ the first term below is absent, its exponent $2k-3$ being negative),
\[
\overline\Upsilon(X_G)=(k-1)\,G''\,\eb_1\eb_2^{\,2k-3}+(-1)^{|G|}\bigl(\eb_2(G')\,\eb_1^{\,2k-1}-\eb_1(G')\,\eb_2^{\,2k-1}\bigr).
\]
Then $H^0=\C A_k$; $H^1$ has basis $\kappa A_k,\ \rho A_k,\ \overline\Upsilon$ (here $\kappa A_k=\Upsilon_{-k/2,k/2}$ of \cite{BFBo}); $H^2$ has basis $\omega A_k,\ \kappa\cup\overline\Upsilon,\ \rho\cup\overline\Upsilon$, where
\begin{align*}
(\omega A_k)(X_G,X_H)&=\omega(X_G,X_H)\circ\eb_1\eb_2^{\,2k-1},\\
(\kappa\cup\overline\Upsilon)(X_G,X_H)&=G'\,\overline\Upsilon(X_H)-(-1)^{|G||H|}H'\,\overline\Upsilon(X_G),\\
(\rho\cup\overline\Upsilon)(X_G,X_H)&=\eb_1\eb_2(G)\,\overline\Upsilon(X_H)-(-1)^{|G||H|}\eb_1\eb_2(H)\,\overline\Upsilon(X_G);
\end{align*}
and $H^3$ is spanned by $\kappa\cup\rho\cup\overline\Upsilon$. In particular $H^\bullet(\g,\D^{\,2}_{-k/2,k/2})$ is a free module of rank $2$ over $\Lambda(\kappa,\rho)$, with generators $A_k$ (degree $0$) and $\overline\Upsilon$ (degree $1$).
\end{enumerate}
\end{proposition}

\begin{proof}
\emph{Step 1 ($\kappa$, $\rho$ and $\omega$ are cocycles).} $\kappa$ and $\rho$ are even $1$-cocycles of $\g$ with values in $\Oh$, with $\g$ acting by $X\cdot f=X(f)$. Consequently, for every $\lambda$ they are even $1$-cocycles with values in $\D^{\,2}_{\lambda,\lambda}$, a function being identified with the corresponding multiplication operator (indeed $[\Lie^\lambda_X,f]=X(f)$); both cocycles have polynomial values.

Put $R(G)=\eb_1\eb_2G$. Since $\eb_i^{\,2}=-\partial_x$ and $\eb_2\eb_1=-\eb_1\eb_2$, Lemma~\ref{lem:g0}(v) gives, for $\eb_\pm=\eb_1\pm i\eb_2$,
\[
[X_G,\eb_\pm]=-\tfrac12\bigl(G'\pm i\,R(G)\bigr)\,\eb_\pm=:c_\pm(G)\,\eb_\pm .
\]
Indeed, $$[X_G,\eb_1+i\eb_2]=\frac12[(-G'-iR)\eb_1+(R-iG')\eb_2]=\frac12(-G'-iR)(\eb_1+i\eb_2);$$ similarly for $\eb_-$. The Jacobi identity for $X_G,X_H,\eb_\pm$ yields
\[
c_\pm(\{G,H\})=X_G\bigl(c_\pm(H)\bigr)-(-1)^{|G||H|}X_H\bigl(c_\pm(G)\bigr),
\]
because the quadratic terms $$(-1)^{|G||H|}c_\pm(H)c_\pm(G)-c_\pm(G)c_\pm(H)$$ cancel by supercommutativity of $\Oh$. So $c_\pm$ are $1$-cocycles with values in $\Oh$, and so are $$\kappa=-(c_++c_-)\quad\text{and}\quad \rho=i(c_+-c_-).$$ Both are even. As a check, $$\rho(\{X_x,X_{x^2}\})=\rho(X_{x^2})=2\theta_1\theta_2=X_x(\rho(X_{x^2})).$$ (Alternatively, for $\kappa$: expanding $[L^\lambda_{X_G},L^\lambda_{X_H}]=L^\lambda_{[X_G,X_H]}$ in powers of $\lambda$, the coefficient of $\lambda$ is the cocycle identity.)

\emph{Step 2 (detection principle).} The evaluation $$\ev:\D^{\,2}_{\lambda,\mu}\to M,\quad \ev(A)(F)=(AF)(0),$$ is $\g_0$-equivariant and is the map entering the isomorphism of Proposition~\ref{prop:comp}. Hence, for a cocycle $\Upsilon\in Z^n(\g,\D^{\,2}_{\lambda,\mu})$, the $\t$-invariant part $\pi(\ev\circ\Upsilon|_{\g_0})$ is a cocycle of $\bigl(\Lambda\t^*\otimes C(\n,M)\bigr)^\t$, whose differential is $1\otimes d_\n$ (Proposition~\ref{prop:n}(i)). Its components in $\Lambda^a\t^*\otimes C^{n-a}(\n,M)^\t$ have classes in $\Lambda^a\t^*\otimes H^{n-a}(\n,M)^\t$ that depend only on $[\Upsilon]$ and give the decomposition of Proposition~\ref{prop:n}(i). In particular $[\Upsilon]\ne0$ as soon as one component is not a coboundary. Note also $$\ev(f\circ A)=f(0)\,\ev(A)\quad\text{for}\quad f\in\Oh.$$

For $X\in\g_0$, $(XG)(0)=0$, and $(\Lie^\mu_XG)(0)=\mu G(0)$ for $X=X_x$ and $0$ for the other generators of $\g_0$, which is the action on $\C_\mu$. The rest is Proposition~\ref{prop:comp} and Proposition~\ref{prop:n}(i).

\emph{Step 3 (Bockstein-type cocycle).} Let $k\ge1$, $\lambda\in\C$, $\nu=\lambda+\frac k2$, and $$A_k=\eb_1\eb_2^{\,2k-1}:\Fh_\lambda\to\Fh_{\lambda+k}.$$ Define
\[
\overline\Upsilon_k(X_G)=(k-1)\,G''\,\eb_1\eb_2^{\,2k-3}+(-1)^{|G|}\bigl(\eb_2(G')\,\eb_1^{\,2k-1}-\eb_1(G')\,\eb_2^{\,2k-1}\bigr)
\]
(first term absent for $k=1$). Then, for all $G\in\g$,
\[
X_G\cdot A_k=\nu\,\overline\Upsilon_k(X_G)\quad\text{in }\D^{\,2}_{\lambda,\lambda+k}.
\]
Consequently $\overline\Upsilon_k$ is an even $1$-cocycle with values in $\D^{\,2}_{\lambda,\lambda+k}$ for every $\lambda$ (in particular for $\lambda=-k/2$, where $A_k$ is invariant and $\overline\Upsilon_k$ is not a coboundary).

Both sides are linear in $G$. For $X_1$ and $X_{\theta_a}$ both vanish ($\eb_i$ commutes with them by Lemma~\ref{lem:g0}(v), and $G'=0$). For $X_x$ and $z$ the right side is $0$ and the left side is $0$ by the weight and charge computation used for the invariance of $A_k$ (it only needs $\mu-\lambda=k$). For $Q_1$ the computation of the proof of Proposition~\ref{prop:rep}(b) gives $$Q_1\cdot B_m=\nu\,\partial_x^m\eb_2\quad\text{for}\quad \mu-\lambda=k,\quad m=k-1,$$ hence $$Q_1\cdot A_k=\nu\,\eb_2^{\,2k-1}=\nu\overline\Upsilon_k(Q_1);$$ $Q_2$ is analogous. Finally $e=4Q_1^2$ gives $$e\cdot A_k=4\nu\,Q_1\cdot\eb_2^{\,2k-1}$$ Put $m=k-1$, $G=x\theta_1$, $B=\eb_1\eb_2$, and recall $\mu-\lambda=k$. For an odd operator $A$ one has $$Q_1\cdot A=[X_G,A]+\mu\theta_1A+\lambda A\theta_1$$ (anticommutator). Apply this to $$A=\eb_2^{\,2k-1}=(-1)^m\eb_2\partial_x^m,$$ using $$[X_G,\eb_2]=-\frac12(\theta_2\eb_1+\theta_1\eb_2)$$ (Lemma~\ref{lem:g0}(v)), $$[X_G,\partial_x^m]=-m\theta_1\partial_x^m-\frac m2\eb_1\partial_x^{m-1},\quad \eb_2\theta_1=-\theta_1\eb_2\quad\text{and}\quad \eb_2\eb_1=-B.$$ The coefficient of $\theta_1\eb_2\partial_x^m$ is $$-\frac12-m+(\mu-\lambda)=\frac12,$$ and one obtains
\[
Q_1\cdot\eb_2^{\,2k-1}=(-1)^m\Bigl(-\tfrac12\theta_2\eb_1\partial_x^m+\tfrac12\theta_1\eb_2\partial_x^m-\tfrac m2B\partial_x^{m-1}\Bigr).
\]
Since $$\eb_a^{\,2k-1}=(-1)^m\eb_a\partial_x^m\quad\text{and}\quad \eb_1\eb_2^{\,2k-3}=(-1)^{m-1}B\partial_x^{m-1},$$ this gives
\[
e\cdot A_k=\nu\Bigl(2(k-1)\,\eb_1\eb_2^{\,2k-3}-2\theta_2\eb_1^{\,2k-1}+2\theta_1\eb_2^{\,2k-1}\Bigr)=\nu\,\overline\Upsilon_k(e),
\]
because $G=x^2$ has $G''=2$, $\eb_2(G')=-2\theta_2$ and $\eb_1(G')=-2\theta_1$.

Cocycle: $\delta(\delta A_k)=0$ gives $\nu\,\delta\overline\Upsilon_k=0$. Each coefficient of $\delta\overline\Upsilon_k$ applied to a monomial is a polynomial in $\lambda$ (the operators $\overline\Upsilon_k(X_G)$ do not depend on $\lambda$), vanishing for $\nu\neq0$, hence identically.

(a) By Step~1, $\kappa,\rho,\omega$ are cocycles. Let $\xi_0=\ev(1)$, the functional $F\mapsto F(0)$. Then $$\kappa(X_x)=1,\quad \kappa(z)=0,\quad \rho(X_x)=\eb_1\eb_2(x)=0\quad\text{and} \quad \rho(z)=\eb_1\eb_2(\theta_1\theta_2)=-1,$$ so by Step~2 the classes $[\kappa],[\rho],[\omega]$ have components $\varepsilon_1\otimes\xi_0$, $-\varepsilon_2\otimes\xi_0$ and $\omega(X_x,z)=-1$, that is $-\varepsilon_1\wedge\varepsilon_2\otimes\xi_0$, where $\varepsilon_1,\varepsilon_2$ is the basis of $\t^*$ dual to $(X_x,z)$. These are nonzero, and by Theorem~\ref{thm:main} (dimensions $2$ and $1$) they form bases. The multiplicative statement follows because $\kappa\cup\kappa=\rho\cup\rho=0$ and $\omega=\kappa\cup\rho\ne0$.

(b) By Proposition~\ref{prop:n} and Proposition~\ref{prop:comp}, $H^0$ is one-dimensional, spanned by the invariant operator $A$ with $\ev(A)$ dual to $c_{k-1}$. Since $\ev(A_k)(F)=(-1)^k(k-1)!\times(\text{coefficient of }x^{k-1}\theta_1\theta_2\text{ in }F)\neq0$, $A_k$ is this operator as soon as it is invariant, which we now prove for every $k\ge1$.

\emph{Invariance of $A_k$.} Put $B=\eb_1\eb_2$ and $m=k-1$. Since $\eb_2^{\,2}=-\partial_x$, $A_k=(-1)^m\partial_x^mB$, so it suffices to show that $B_m:=\partial_x^mB$ is invariant for $(\lambda,\mu)=(-k/2,k/2)$. The algebra $\g$ is generated by $\g_0$ and $X_1$ (because $[Q_a,X_1]=-X_{\theta_a}$), so it is enough to treat these generators.
\begin{itemize}[leftmargin=*]
\item $X_1$: $B_m$ has constant coefficients, so $X_1\cdot B_m=0$.
\item $X_x$: $X_x\cdot B_m=[X_x,B_m]+(\mu-\lambda)B_m=(-k+k)B_m=0$, since each of the $2k$ factors $\eb$ (counting $\partial_x=-\eb_1^2$ as two) has weight $-\frac12$ under $\mathrm{ad}\,X_x$.
\item $z$: $[z,B]=[z,\eb_1]\eb_2+\eb_1[z,\eb_2]=-\frac12\eb_2^{\,2}+\frac12\eb_1^{\,2}=0$, $[z,\partial_x]=0$ and $z'=0$, so $z\cdot B_m=0$.
\item $Q_1$ ($G=x\theta_1$, $G'=\theta_1$): from $\{X_G,\eb_1\}=\frac12(-\theta_1\eb_1+\theta_2\eb_2)$ and $\{X_G,\eb_2\}=-\frac12(\theta_2\eb_1+\theta_1\eb_2)$ one gets $[X_G,B]=-\theta_1B+\frac12\eb_2$; moreover $B\circ\theta_1=\theta_1B-\eb_2$ and $[X_G,\partial_x]=-\theta_1\partial_x-\frac12\eb_1$. Using $\eb_1B=-\partial_x\eb_2$ we obtain
\[
[X_G,B_m]=-(m+1)\theta_1B_m+\tfrac{m+1}2\partial_x^m\eb_2,\qquad B_m\circ\theta_1=\theta_1B_m-\partial_x^m\eb_2 .
\]
Hence $Q_1\cdot B_m=[X_G,B_m]+\mu\theta_1B_m-\lambda B_m\theta_1=(\mu-\lambda-m-1)\,\theta_1B_m+\bigl(\tfrac{m+1}2+\lambda\bigr)\partial_x^m\eb_2$, and both coefficients vanish for $\mu-\lambda=k$, $m=k-1$, $\lambda=-k/2$.
\item $Q_2$: the exchange of the indices $1$ and $2$ preserves $\alpha_2$, sends $Q_1$ to $Q_2$ and $B$ to $-B$.
\item $e$: $[Q_1,Q_1]=\frac12e$ gives $e=4Q_1^2$, so $e\cdot B_m=0$.
\end{itemize}
Thus $A_k$ is invariant, $\kappa A_k$ is a cocycle (as in \cite{BFBo}) and $H^0=\C A_k$.

Next, $$\overline\Upsilon(X_x)=\overline\Upsilon(z)=0,\quad \overline\Upsilon(Q_1)=\eb_2^{\,2k-1}\quad\text{and}\quad \overline\Upsilon(Q_2)=-\eb_1^{\,2k-1}.$$ Since $\ev(\eb_a^{\,2k-1})(F)=c\,\beta_a(F)$, with $c=(-1)^{k-1}(k-1)!$ and $\beta_a(F)$ the coefficient of $x^{k-1}\theta_a$ in $F$, we get $$\ev(\overline\Upsilon(Q_+))=c(\beta_2-i\beta_1)\quad\text{and} \ev(\overline\Upsilon(Q_-))=c(\beta_2+i\beta_1).$$ In the Koszul model of Proposition~\ref{prop:n} this is the cochain $\varphi$ with $\varphi(b^-_{k-1}u_+)=-2ic$ and $\varphi(b^+_{k-1}u_-)=2ic$. The chain $b^-_{k-1}u_+-b^+_{k-1}u_-$ (that is, $(\alpha,\beta)=(1,-1)$ in the notation of the proof of Proposition~\ref{prop:n}) is a cycle because $\alpha+\beta=0$ and $\nu_k=0$, and it generates $H_1$; the value of $\varphi$ on it is $-4ic\neq0$, so $[\overline\Upsilon|_\n]$ spans $H^1(\n,M)^\t=\C\xi_1$.

Now $\kappa(Q_a)$, $\rho(Q_a)$ are functions vanishing at the origin, so by Step~2 they contribute nothing against $Q_a$. Hence the components are: $$\kappa A_k\mapsto\varepsilon_1\otimes\xi_0'\quad\text{and}\quad\rho A_k\mapsto-\varepsilon_2\otimes\xi_0'\quad (\xi_0'=\ev(A_k)),$$$$ \overline\Upsilon\mapsto\xi_1,\quad\omega A_k\mapsto-\varepsilon_1\wedge\varepsilon_2\otimes\xi_0',\quad\kappa\cup\overline\Upsilon\mapsto\varepsilon_1\otimes\xi_1,\quad\rho\cup\overline\Upsilon\mapsto-\varepsilon_2\otimes\xi_1$$ (up to nonzero scalars depending on sign conventions, which do not affect linear independence), and $$\kappa\cup\rho\cup\overline\Upsilon\mapsto-\varepsilon_1\wedge\varepsilon_2\otimes\xi_1.$$ They lie in distinct bidegrees or involve distinct $\varepsilon_i$, so they are independent, and by the dimensions of Theorem~\ref{thm:main} they form bases. The module statement is the same independence read over $\Lambda(\kappa,\rho)$.
\end{proof}

\begin{remark}
By Theorem~\ref{thm:main} the cocycle $\widetilde\Upsilon_{\lambda,\lambda}$ of \cite{BFBo} is cohomologous to $a\kappa+b\rho$ for some constants $a,b$ (for $\lambda=0$ one has $\widetilde\Upsilon_{0,0}=\rho$, so $(a,b)=(0,1)$). Note that $\overline\Upsilon_k$ vanishes on $\t$, $X_1$, $X_{\theta_1}$, $X_{\theta_2}$ and is supported on $\n=\mathrm{Span}(e,Q_1,Q_2)$.
\end{remark}



\begin{thebibliography}{99}

\bibitem{BFBo} N.~Ben Fraj, M.~Boujelbene, \emph{Cohomology of $\mathfrak{osp}(2|2)$ acting on the spaces of linear differential operators on the superspace $\mathbb R^{1|2}$}, Math.\ Notes\ \textbf{92} (2012), 302--311.\\

\bibitem{BBA} I.~Basdouri, M.~Ben Ammar, \emph{Cohomology of $\mathfrak{osp}(1|2)$ with coefficients in $\mathfrak D_{\lambda,\mu}$}, Lett.\ Math.\ Phys.\ \textbf{81} (2007), 239--251.\\

\bibitem{BF} N.~Ben Fraj, \emph{Cohomology of $\mathcal K(2)$ acting on linear differential operators on the superspace $\mathbb R^{1|2}$}, Lett.\ Math.\ Phys.\ \textbf{86} (2008), 159--175.\\

\bibitem{Lec} P.~B.~A. Lecomte, \emph{On the cohomology of $\mathfrak{sl}(n+1,\mathbb R)$ acting on differential operators and $\mathfrak{sl}(n+1,\mathbb R)$-equivariant symbols}, Indag.\ Math.\ (N.S.) \textbf{11} (2000), 95--114.\\

\bibitem{PP} A.~Polishchuk, L.~Positselski, \emph{Quadratic algebras}, University Lecture Series \textbf{37}, Amer.\ Math.\ Soc., 2005.\\

\bibitem{Pri} S.~B. Priddy, \emph{Koszul resolutions}, Trans.\ Amer.\ Math.\ Soc.\ \textbf{152} (1970), 39--60.\\

\bibitem{AALO} B.~Agrebaoui, F.~Ammar, P.~Lecomte, V.~Ovsienko, \emph{Multi-parameter deformations of the module of symbols of differential operators}, Int.\ Math.\ Res.\ Not.\ \textbf{16} (2002), 847--869.\\

\bibitem{ABFO} B.~Agrebaoui, N.~Ben Fraj, M.~Ben Ammar, V.~Ovsienko, \emph{Deformations of modules of differential forms}, J.~Nonlinear Math.\ Phys.\ \textbf{10} (2003), 148--156.\\

\bibitem{NR} A.~Nijenhuis, R.~W. Richardson Jr., \emph{Deformations of homomorphisms of Lie groups and Lie algebras}, Bull.\ Amer.\ Math.\ Soc.\ \textbf{73} (1967), 175--179.


\end{thebibliography}
\end{document}